\documentclass{amsart}

\usepackage{amsmath, amssymb, amsthm, mathtools}
\usepackage{aliascnt}
\usepackage{bbm}
\usepackage{microtype}
\usepackage{enumitem}
\usepackage{xcolor}
\usepackage{hyperref}
\usepackage[nameinlink, capitalize, noabbrev]{cleveref}
\usepackage{svg}
\usepackage{dsfont}
\usepackage[normalem]{ulem}
\usepackage{float}

\usepackage{tikz}
\usepackage{tikz-cd}
\usetikzlibrary{arrows.meta, positioning, calc}

\hypersetup{
  colorlinks=true,
  linkcolor=teal,
  citecolor=magenta,
  urlcolor=teal,
}

\numberwithin{equation}{section}

\newtheorem{mainthm}{Theorem}

\newaliascnt{maincor}{mainthm}
\newtheorem{maincor}[maincor]{Corollary}
\aliascntresetthe{maincor}

\newaliascnt{mainprop}{mainthm}

\aliascntresetthe{mainprop}

\newaliascnt{mainquestion}{conjecture}
\newtheorem{mainquestion}[mainquestion]{Question}
\aliascntresetthe{mainquestion}

\newtheorem{proposition}{Proposition}[section]

\newaliascnt{lemma}{proposition}
\newtheorem{lemma}[lemma]{Lemma}
\aliascntresetthe{lemma}

\newaliascnt{corollary}{proposition}
\newtheorem{corollary}[corollary]{Corollary}
\aliascntresetthe{corollary}

\newaliascnt{theorem}{proposition}
\newtheorem{theorem}[theorem]{Theorem}
\aliascntresetthe{theorem}

\newaliascnt{question}{proposition}

\aliascntresetthe{question}

\newaliascnt{example}{proposition}
\newtheorem{example}[example]{Example}
\aliascntresetthe{example}

\theoremstyle{definition}

\newcounter{convention}
\newtheorem*{convention}{Convention}

\AtBeginEnvironment{convention}{%
    \refstepcounter{convention}%
}

\crefname{convention}{Convention}{Conventions}
\Crefname{convention}{Convention}{Conventions}

\crefformat{convention}{#2Convention#3}
\Crefformat{convention}{#2Convention#3}

\newaliascnt{definition}{proposition}
\newtheorem{definition}[definition]{Definition}
\aliascntresetthe{definition}

\crefname{mainthm}{Theorem}{Theorems}
\Crefname{mainthm}{Theorem}{Theorems}

\crefname{maincor}{Corollary}{Corollaries}
\Crefname{maincor}{Corollary}{Corollaries}

\crefname{mainprop}{Proposition}{Propositions}
\Crefname{mainprop}{Proposition}{Propositions}

\crefname{conjecture}{Conjecture}{Conjectures}
\Crefname{conjecture}{Conjecture}{Conjectures}

\crefname{mainquestion}{Question}{Questions}
\Crefname{mainquestion}{Question}{Questions}

\crefname{proposition}{Proposition}{Propositions}
\Crefname{proposition}{Proposition}{Propositions}

\crefname{lemma}{Lemma}{Lemmas}
\Crefname{lemma}{Lemma}{Lemmas}

\crefname{corollary}{Corollary}{Corollaries}
\Crefname{corollary}{Corollary}{Corollaries}

\crefname{theorem}{Theorem}{Theorems}
\Crefname{theorem}{Theorem}{Theorems}

\crefname{question}{Question}{Questions}
\Crefname{question}{Question}{Questions}

\crefname{example}{Example}{Examples}
\Crefname{example}{Example}{Examples}

\crefname{definition}{Definition}{Definitions}
\Crefname{definition}{Definition}{Definitions}

\newcommand{\Aut}{\operatorname{Aut}}

\newcommand{\edgelink}[2]{%
    \hyperref[#1]{\ensuremath{\mathrm{#2}}}%
}

\title[Soficity and being of finite type for groups]{On the equivalence of soficity and finite type for groups}
\author{U. Marín-Etxebarria and J. Uria-Albizuri}

\address{Unai Marín-Etxebarria: Department of Mathematics, University of the Basque Country UPV/EHU, 48080 Bilbao, Spain}
\email{unai.marin@ehu.eus}

\address{Jone Uria-Albizuri: Department of Mathematics, University of the Basque Country UPV/EHU, 48080 Bilbao, Spain}
\email{jone.uria@ehu.eus}

\thanks{Both authors are supported by the Basque Government, grant
IT1913-26. The second author is also supported by Spanish Government, grant PID2020-117281GB-I00, partly with FEDER funds and Ministry of Science, Innovation and Universities of Spain, grant  PCI2024-155096-2.}
\begin{document}

\begin{abstract}
We address a question posed by Penland and Šunić concerning the equivalence of soficity and finite type for groups. We establish this equivalence under weaker hypotheses than those previously known, showing that either level-transitivity or a weak form of fractality alone suffices. In particular, our results cover all groups acting on the binary rooted tree and, more generally, all subgroups of Sylow pro-$p$ groups. At the heart of our approach lies an algebraic characterization of context equivalence, which enables us to establish, under suitable hypotheses, the equivalence between the symbolic-dynamical notion of finite context and the algebraic notion of regular branching. Remarkably, in the presence of a weak form of fractality, this equivalence extends to self-similar groups that are not necessarily closed. However, the hypotheses ensuring the equivalence of soficity and finite type cannot be dispensed with altogether. Indeed, for every $d\geq 3$, we construct sofic tree shift groups that are not of finite type, thereby answering the question in the negative in full generality. Finally, we provide a range of examples which, together with our main results, yield a comprehensive picture of the interplay between soficity, finite type and finite context on the symbolic-dynamical side, and branching, fractality and level-transitivity on the algebraic side.
\end{abstract}

\maketitle

\section{Introduction}

Groups acting on regular rooted trees possess an intrinsic symbolic-dynamical nature. This interplay manifests itself, for instance, in the description of self-similar groups by finite-state automata, in the study of their actions on the boundary of the tree as dynamical systems \cite{Nekrashevych2005}, and in the investigation of the domino problem on their associated Schreier graphs \cite{Bartholdi2022Domino}.

More directly relevant to the present work is the fact that, for a finite alphabet $\Sigma$, the \emph{portrait map} defines a bijection between $\Aut(\Sigma^*)$ and $\mathrm{Sym}(\Sigma)^{\Sigma^*}$. Thus, automorphisms of $\Sigma^*$ can be regarded as infinite labelled trees, and hence studied as symbolic objects (see \cref{sec:preliminaries} for details). This perspective has been extensively exploited in the literature. For instance, \v{S}uni\'c and the second author study portrait growth in contracting regular branch groups \cite{SunicUria2023}; Bartholdi and Noce investigate portraits through formal languages \cite{BartholdiNoce2023}; and Siegenthaler and Zugadi-Reizabal describe groups through equations on their portraits \cite{SiegenthalerZugadi2012,Siegenthaler2010}. A substantial body of work (see the references below) also concerns groups defined by constraints on their portraits, particularly finitely constrained groups, to which we shall return later. Together, these developments illustrate how the portrait approach has become a systematic framework for investigating the structural and symbolic properties of groups acting on rooted trees.

Indeed, this identification is not merely set-theoretic. The group $\Aut(\Sigma^*)$ naturally carries a profinite topology, whose neighbourhood basis at the identity is given by the level stabilizers, while the space $\mathrm{Sym}(\Sigma)^{\Sigma^*}$ is endowed with the prodiscrete topology; the portrait map is in fact a homeomorphism between these two spaces. For a finite alphabet $A$, tree symbolic dynamics studies precisely subsets $X\subseteq A^{\Sigma^*}$ that are closed both under taking sections and with respect to the prodiscrete topology. Such subsets are called \emph{tree shifts} and, under the portrait identification, they correspond precisely to closed self-similar subsets of $\Aut(\Sigma^*)$. The present paper is concerned with the two most important classes of tree shifts.

On the one hand, given a depth $n$ and a finite collection $\mathcal P\subseteq A^{\Sigma^{n-1}}$ of patterns on the first $n-1$ levels, one considers the set $X_{\mathcal P}$ of all labelled trees whose block of depth $n$, rooted at any vertex, belongs to $\mathcal P$. The resulting space is called a \emph{tree shift of finite type}. As it turns out, the finite type property admits a remarkable algebraic characterization, originating in the work of Grigorchuk \cite[Proposition~7.5]{Grigorchuk2011} and further developed by \v{S}uni\'c \cite[Theorem~3]{SunicHausdorff}. Together, they show that the groups of finite type are precisely the closed self-similar regularly branched groups, where level transitivity is not necessarily assumed (see \cref{conv:regular-branch}). More precisely:

\begin{theorem}[Grigorchuk--\v{S}uni\'c]\label{thm:finite type-branching-criterion}
Let $G\leq\Aut(\Sigma^*)$ be closed and self-similar. The following conditions are equivalent:
\begin{enumerate}
    \item $G$ is of finite type;
    \item $G$ is regularly branched over some level stabilizer;
    \item $G$ is regularly branched.
\end{enumerate}
\end{theorem}

The other important class consists of \emph{sofic tree shifts}, that is, tree shifts that can be described by finite unrestricted Rabin automata or, equivalently, as images of tree shifts of finite type under cellular automata. It is well known that every tree shift of finite type $X_{\mathcal P}$ is sofic (for instance, one may construct a finite automaton with state set $\mathcal P$ accepting $X_{\mathcal P}$), whereas the converse fails in general: finite automata can recognize restrictions that cannot be described by finitely many local patterns. A classical example is the \emph{even shift}. We refer the reader to \cite{CeccheriniSilbersteinCoornaertFiorenziSunic} for a detailed account of these facts.

The main purpose of this paper is to understand whether this phenomenon persists in the group setting, or whether, on the contrary, the two main classes of tree shifts coincide once a group structure is imposed. Indeed, motivated by the characterization in \cref{thm:finite type-branching-criterion}, Penland and \v{S}uni\'c initiated a systematic study of sofic tree shift groups in \cite{PenlandSunic}, and one of their main results establishes the following.

\begin{theorem}[Penland--\v{S}uni\'c]\label{thm:pensun}
Let $G\leq\Aut(\Sigma^*)$. If the normalizer of $G$ in $\Aut(\Sigma^*)$ contains a fractal, level-transitive subgroup, then $G$ is a sofic tree shift group if and only if $G$ is of finite type.
\end{theorem}

Thus, under suitable group-theoretic assumptions, the distinction between soficity and finite type disappears. Penland and \v{S}uni\'c also pointed out that no example of a sofic tree shift group that was not of finite type was known, leaving open the possibility that the equivalence might hold in full generality. The question, also stated explicitly in Penland's dissertation \cite[Question 5.3.2.]{PenlandThesis}, is the starting point of the present paper.

\begin{mainquestion}[Penland--\v{S}uni\'c]\label{qst:sofic-finitetype}
Is every sofic tree shift group of finite type?
\end{mainquestion}

We provide a comprehensive answer to \cref{qst:sofic-finitetype}. In order to do so, we exploit a third characterization of soficity, due to Aubrun and B\'eal \cite{AubrunBeal}, in terms of \emph{contexts}, which turns out to be particularly well suited to the study of self-similar groups. Intuitively, two configurations have the same context when every occurrence of one of them as a section can be replaced by the other without leaving the ambient space. Let us give a formal definition.

\begin{definition}\label{def:context equivalence}
    For a subset $X\subseteq A^{\Sigma^*}$ and $a,b\in X$, we write $a\sim_X b$ if the following two conditions hold:
\begin{enumerate}
    \item For every $g\in X$ and $v\in\Sigma^*$ such that $g_v=a$, there exists $h\in X$ with $h_v=b$ and $h_{(w)}=g_{(w)}\text{ for every }w\notin v\Sigma^*;$
    \item the same condition holds with $a$ and $b$ interchanged.
\end{enumerate}

This defines an equivalence relation $\sim_X$ on $X$, called the \emph{context relation}.
\end{definition}

 A tree shift $X$ is called \emph{finite context} if $\sim_X$ has finitely many equivalence classes. Aubrun and B\'eal proved in \cite[Section~3.5]{AubrunBeal} that sofic tree shifts are finite context. This is intuitively clear, since the context structure of a tree shift recognized by a finite automaton is governed by its finitely many states. Perhaps more strikingly, they also proved the converse \cite[Proposition~11]{AubrunBeal}, yielding the following characterization.

\begin{theorem}[Aubrun--B\'eal]\label{intro-thm:sofic-finite context}
Let $X\subseteq A^{\Sigma^*}$ be a tree shift. Then $X$ is sofic if and only if $X$ is finite context.
\end{theorem}

An important feature of this characterization is that context equivalence can be defined without requiring the underlying collection of configurations to be closed. Similarly, although finite type groups are characterized through regular branching in the closed self-similar setting, the algebraic notion of regular branching remains meaningful without the assumption of closedness. It is therefore natural to investigate the relationship between finite context and regular branching in the broader class of (not necessarily closed) self-similar groups. This is the perspective adopted throughout the paper.

The whole article is organized around an algebraic characterization of contexts. For each $g\in G$, we define $V(g)$ to be the set of vertices at which $g$ may occur as a section of an element of $G$, and we associate with $g$ a subgroup $K_g\leq G$ depending on $V(g)$. We prove the following.

\begin{mainthm}\label{intro-thm:contextcharacterization}
Let $g,h\in G$. Then $g\sim_G h$ if and only if
\[
V(g)=V(h)
\qquad\text{and}\qquad
Kg=Kh,
\]
where $K:=K_g=K_h$.
\end{mainthm}

The nature of this characterization establishes a direct connection between the context and branching structures of a group. For instance, a straightforward application of \cref{intro-thm:contextcharacterization} shows that every self-similar regularly branched group is finite context (see \cref{prop:regbr-fincon}), providing an abstract analog of the classical implication ``finite type $\Rightarrow$ sofic''. Similarly, one readily obtains that every level-transitive, self-similar, finite context group is branch (see \cref{cor:finite context-branch}). These results, together with the simplicity of their proofs, suggest that context analysis is a natural framework for addressing \cref{qst:sofic-finitetype}. 

In fact, we obtain a precise characterization of when finite context implies regular branching. We define the \emph{section-surjective part} of $G$ by
\[
G_S=
\left\{
g\in G\mid V(g)=\Sigma^*
\right\}.
\]
Thus, $G_S$ consists of those elements that can occur as sections at every vertex. We prove that if $G$ is finite context, then $G_S$ is a subgroup of $G$. More importantly, a self-similar, finite context group $G\leq\Aut(\Sigma^*)$ is regularly branched if and only if $[G:G_S]<\infty$ (\cref{cor:ss-index-obstruction}). The problem therefore reduces to identifying conditions under which $G_S$ has finite index in $G$.

For instance, fractal groups already satisfy $G=G_S$, so the equivalence ``sofic $\iff$ finite type'' follows immediately, without the need for level-transitivity. Motivated by this observation, we call a group \emph{section-surjective} when $G=G_S$, thereby weakening the fractality assumption. We go a step further in \cref{subsec:almost-section-surjective}, where we introduce \emph{almost section-surjectivity}, a further relaxation of this condition, and establish the following result.

\begin{mainthm}\label{thm:intro-almost-section-surjective}
Let $G\leq\Aut(\Sigma^*)$ be self-similar and almost section-surjective. Then
\[
G\text{ is finite context}
\quad\Longleftrightarrow\quad
G\text{ is regularly branched}.
\]
\end{mainthm}

For closed groups, this yields the following corollary.

\begin{maincor}\label{cor:intro-almost-section-surjective}
Let $G\leq\Aut(\Sigma^*)$ be almost section-surjective. Then
\[
G\text{ is a sofic tree shift group}
\quad\Longleftrightarrow\quad
G\text{ is of finite type}.
\]
\end{maincor}

However, the level-transitivity assumption in \cref{thm:pensun} is far from superfluous. On the contrary, when combined with closedness, it provides a distinct mechanism through which finite context forces regular branching, independently of any fractality or section-surjectivity assumption. We thus obtain the following result.

\begin{mainthm}\label{thm:intro-level-transitive}
Let $G\leq\Aut(\Sigma^*)$ be level-transitive. Then
\[
G\text{ is a sofic tree shift group}
\quad\Longleftrightarrow\quad
G\text{ is of finite type}.
\]
\end{mainthm}

An especially relevant application concerns the Sylow pro-$p$ subgroup $W_p$ of the automorphism group of the regular $p$-ary tree. Indeed, every infinite self-similar subgroup of $W_p$ is level-transitive \cite[Lemma~2.10]{Radi2025}.  Since all finite, self-similar groups are of finite type, and hence sofic, we obtain the following consequence.

\begin{maincor}\label{cor:intro-sylow}
If $p$ is prime and $G\leq W_p$, then
\[
G\text{ is a sofic tree shift group}
\quad\Longleftrightarrow\quad
G\text{ is of finite type}.
\]

In particular, the equivalence holds for every $G\leq\Aut(\{0,1\}^*)$.
\end{maincor}

% Since the full automorphism group of the binary rooted tree is itself a Sylow pro-$2$ group, we obtain the following unrestricted equivalence in degree two.

% \begin{maincor}\label{cor:intro-binary}
% If $G\leq\Aut(\{0,1\}^*)$, then
% \[
% G\text{ is a sofic tree shift group}
% \quad\Longleftrightarrow\quad
% G\text{ is of finite type}.
% \]
% \end{maincor}

Thus, every sofic tree shift group acting on the binary rooted tree is indeed of finite type. Together, these positive results lend further support to the possibility that \cref{qst:sofic-finitetype} might have an affirmative answer in full generality. We show, however, that this is not the case. More precisely, for every $d\geq 3$, we construct a group acting on the $d$-ary tree that is neither level-transitive nor almost section-surjective, yet has the simplest possible nontrivial context structure.

\begin{mainthm}\label{thm:intro-counterexample}
Let $d\geq3$ and let $\Sigma$ be an alphabet with $|\Sigma|=d$. Then there exists an infinite sofic tree shift group $G\leq\Aut(\Sigma^*)$ which is not of finite type. Moreover, $G$ has exactly two context classes and $G_S=\{1\}$.
\end{mainthm}

The picture that emerges from these results is therefore quite complete. On the one hand, soficity does not imply finite type in general. However, the equivalence holds for most of the natural classes of groups acting on rooted trees that arise in practice, including all groups acting on the binary tree, all subgroups of Sylow pro-$p$ groups, all level-transitive groups, and all almost section-surjective groups. Therefore, one of the main contributions of the paper is to replace the conjunction in \cref{thm:pensun} by a disjunction: we no longer require level-transitivity and fractality simultaneously. Rather, these hypotheses become two different mechanisms by which finite type can be recovered from soficity, and the fractality assumption is substantially weakened. More importantly, the context formalism provides a precise algebraic explanation of why the equivalence holds in these cases and fails in general.

We conclude the introduction with a diagram summarizing the logical structure of the paper. The vertices represent the main properties under consideration, and an arrow $X \xrightarrow{a} Y$ means that property $X$ implies property $Y$ under the additional assumption $a$. Self-similarity is implicitly assumed. The reader shall click on the label of an edge to go directly to the corresponding result in the paper.

\begin{figure}[H]
\centering
\begin{tikzpicture}[
  x=1cm,y=1cm,
  >=Latex,
  every node/.style={font=\sffamily},
  property/.style={
    rectangle,rounded corners=5pt,draw=black!38,
    line width=.75pt,fill=blue!3,
    minimum width=2.15cm,minimum height=0.90cm,
    align=center,inner sep=4pt
  },
  propname/.style={font=\scriptsize\sffamily,text=black!63},
  established/.style={draw=black!48,line width=.9pt,-{Latex[length=2.5mm]}},
  newresult/.style={draw=teal!78!black,line width=1.65pt,-{Latex[length=2.8mm]}},
  equivalence/.style={draw=black!55,line width=1.1pt,
    {Latex[length=2.5mm]}-{Latex[length=2.5mm]}},
    equivalenceteal/.style={draw=teal!75!black,line width=1.1pt,
        {Latex[length=2.5mm]}-{Latex[length=2.5mm]}},
  hypothesis/.style={fill=white,inner sep=2.7pt,
    font=\footnotesize\sffamily,rounded corners=2pt},
  newhyp/.style={hypothesis,text=teal!75!black,font=\footnotesize\sffamily\bfseries},
  knownhyp/.style={hypothesis,text=black!70},
]
% --- Vertices: top row and bottom row ---
\node[property] (S)  at (0,2.75) {\textbf{S}\\[-1pt] \scriptsize sofic};
\node[property] (FC) at (4.55,2.75) {\textbf{FC}\\[-1pt] \scriptsize finite context};
\node[property] (B)  at (9.10,2.75) {\textbf{B}\\[-1pt] \scriptsize branch};
\node[property] (FP) at (0,0) {\textbf{FT}\\[-1pt] \scriptsize finite type};
\node[property] (RB) at (4.55,0) {\textbf{RB}\\[-1pt] \scriptsize regularly branched};
\node[property] (GS) at (9.10,0) {\textbf{GS}\\[-1pt] \scriptsize $[G:G_S]<\infty$};

% --- Previously known equivalences and implications ---
\draw[equivalence] (S.east) -- node[knownhyp,above] {$C$} (FC.west);
\draw[equivalence] (FP.east) -- node[knownhyp,below] {$C$} (RB.west);
\draw[established]
  (FP.55) to[out=53,in=-53,looseness=0]
  node[knownhyp,pos=.47,right] {$\varnothing$} (S.305);
\draw[established]
  (RB.28) to[out=27,in=-100,looseness=.94]
  node[knownhyp,pos=.63,right] {$LT$} (B.255);
%\draw[newresult]
%  (RB.east) to[bend left=20]
%  node[newhyp,pos=.48,above] {$\varnothing$} (GS.west);

% --- Results established in this paper (teal) ---
\draw[newresult]
  (S.235) to[out=-138,in=138,looseness=0]
  node[newhyp,pos=.49,left] {\edgelink{thm:intro-level-transitive}{LT}}  (FP.125);
\draw[newresult]
  (FC.235) to[out=-137,in=137,looseness=0]
  node[newhyp,pos=.49,left] {\edgelink{thm:intro-almost-section-surjective}{ASS}} (RB.125);
 \draw[newresult]
   (RB.55) to[out=53,in=-53,looseness=0]
   node[newhyp,pos=.49,right] {\edgelink{prop:regbr-fincon}{\varnothing}} (FC.305);
\draw[newresult] (FC.east) -- node[newhyp,above] {\edgelink{cor:finite context-branch}{LT}} (B.west);
%\draw[newresult]
 % (GS.west) to[bend left=20]
  %node[newhyp,pos=.52,below] {$FC$} (RB.east);
\draw[equivalenceteal] (RB.east) -- node[newhyp,below] {\edgelink{cor:ss-index-obstruction}{FC}} (GS.west);

% --- Legend ---
\begin{scope}[shift={(1.95,-1.23)}]
  \draw[newresult] (-1.5,0)--(-0.5,0);
  \node[anchor=west,font=\scriptsize\sffamily,text=black!76] at (-0.35,0)
    {Results of this paper};
  \draw[established] (3.65,0)--(4.65,0);
  \node[anchor=west,font=\scriptsize\sffamily,text=black!76] at (4.80,0)
    {Known implications};
\end{scope}
\end{tikzpicture}
\caption{Implications between symbolic and algebraic properties of
self-similar groups. The label on an arrow specifies the additional
hypothesis required: $C$ denotes closedness, LT level-transitivity,
ASS almost section-surjectivity, and $\varnothing$ no extra assumption.
Teal arrows indicate results proved in this paper.}
\label{fig:implication-map}
\end{figure}
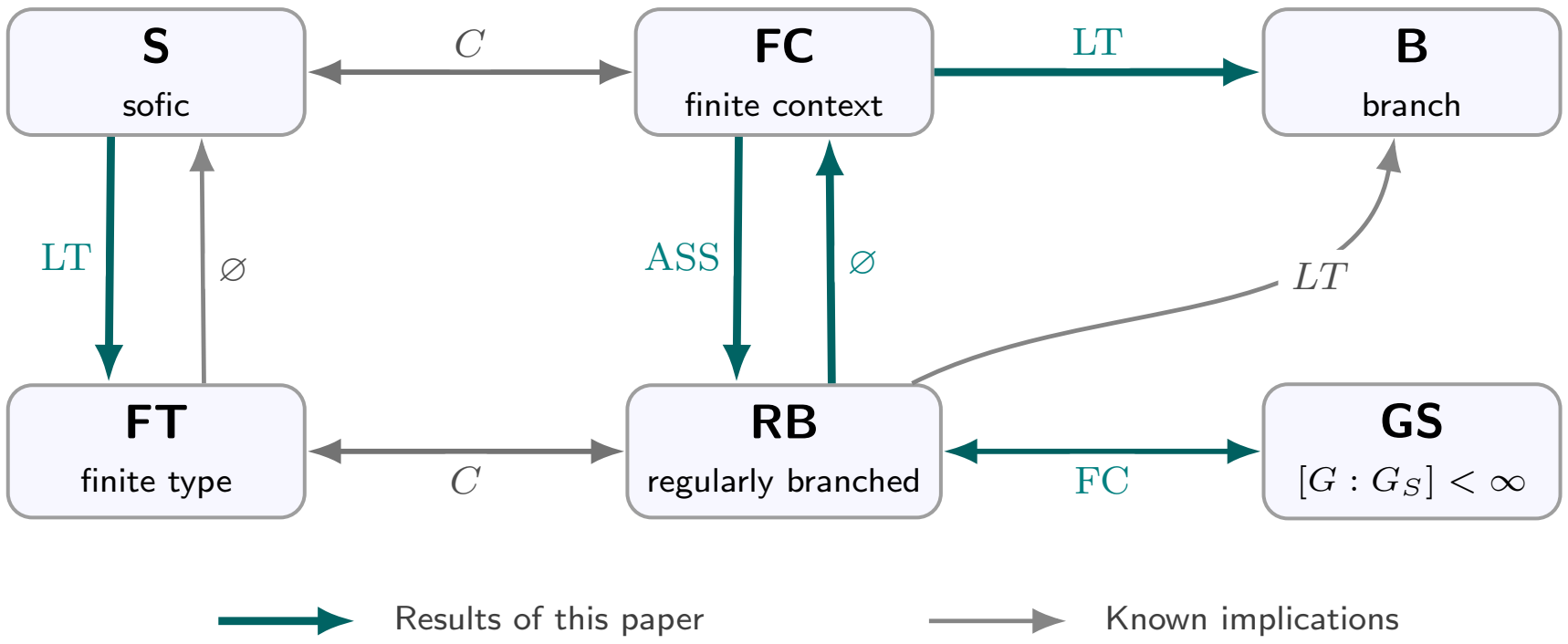

\textit{Organization.} \Cref{sec:preliminaries} introduces the necessary background and notation and is divided into two subsections covering the basics of tree automorphisms and tree shifts, including the notions of soficity and finite type. \Cref{sec:context-structure} explores the connection between algebraic structure and contexts. There, we prove \cref{intro-thm:contextcharacterization}, derive its main consequences and establish the preliminary results needed for the proofs of our main theorems. \Cref{sec:finite context-branching} is devoted to the equivalence between soficity and finite type, first under the assumption of almost section surjectivity in \cref{subsec:almost-section-surjective}, then under that of level-transitivity in \cref{subsec:level-transitive}, and finally to the construction of the counterexample in \cref{subsec:counterexample}. This completes the proofs of \cref{thm:intro-almost-section-surjective,thm:intro-level-transitive,thm:intro-counterexample}. Finally, in \cref{sec:examples-applications}, we present some applications of our results, including the equivalence of soficity and finite type for self-similar subgroups of Sylow pro-$p$ groups, and provide further examples that shed light on the necessity of the various hypotheses imposed throughout the paper.

% \begin{convention}\label{conv:regular-branch}
% \phantomsection
% \label[convention]{convention} We use the term
% \emph{regularly branched} to refer to groups satisfying the
% regular branching condition without necessarily being
% level-transitive, reserving the term \emph{regular branch}
% for regularly branched groups that are level-transitive.
% This distinction reflects the fact that the connection
% between regular branching and finite type depends on the
% index of the maximal branching subgroup and the size of
% the defining patterns, rather than on level-transitivity.
% The perspective of treating regular branching independently
% of level-transitivity is also adopted, for instance, in
% \cite{BartholdiNoce2023,Siegenthaler2010}, with the former
% explicitly using the terminology \emph{regularly branched}.
% In the latter, Siegenthaler proves that a closed self-similar
% group is regularly branched if and only if its associated
% ideal is finitely generated as a branching ideal, providing
% an equation-theoretic analogue of the finite type property.
% This terminological distinction is therefore natural in the
% context of our results, as it allows us to isolate precisely
% where level-transitivity becomes necessary and to distinguish
% the two independent mechanisms underlying our results:
% almost section-surjectivity and level-transitivity.
% \end{convention}

\begin{convention}\label{conv:regular-branch}
\phantomsection
\label[convention]{convention} We use the term
\emph{regularly branched} to refer to groups containing a non-trivial, finite-index, branching subgroup, without necessarily being
level-transitive, reserving the term \emph{regular branch}
for regularly branched groups that are level-transitive.
This distinction reflects the fact that the connection
between regular branching (with level-transitivity) and finite type depends on the
index of the maximal branching subgroup and the size of
the defining patterns, rather than on level-transitivity.
This perspective is also adopted, for instance, in
\cite{BartholdiNoce2023,Siegenthaler2010}, with the former
explicitly using the terminology \emph{regularly branched}.
In the latter, Siegenthaler proves that a closed self-similar
group is regularly branched if and only if its associated
ideal is finitely generated as a branching ideal, providing
an equation-theoretic analogue of the finite type property.
This terminological distinction is therefore natural in the
context of our results, as it allows us to isolate precisely
where level-transitivity becomes necessary and to distinguish
the two independent mechanisms underlying our results:
almost section-surjectivity and level-transitivity. Throughout, \textit{regular branching} refers to the defining property of regularly branched groups.
\end{convention}

\section{Preliminaries}\label{sec:preliminaries}

\subsection{Rooted-tree automorphisms and branching}\label{sec:prel-groups}

Let $\Sigma$ be a finite alphabet of cardinality $d\geq2$. We identify
$\Sigma^*$, the free monoid generated by $\Sigma$, with the regular rooted $d$-ary tree, whose root is the empty
word $\varepsilon$ and whose edges join $v$ to $vx$ for $x\in\Sigma$.
We write $\Sigma^n$ for its $n$th level and $v\Sigma^*$ for the subtree
rooted at $v$.

Let $\Aut(\Sigma^*)$ denote the group of automorphisms of
$\Sigma^*$, i.e., bijections that preserve adjacency. For $g\in\Aut(\Sigma^*)$ and $v\in\Sigma^*$, there exists
a unique permutation $g_{(v)}\in\mathrm{Sym}(\Sigma)$ such that $g(vx)=g(v)g_{(v)}(x)
\text{ for every }x\in\Sigma.$ The permutation $g_{(v)}$ is called the \emph{label} of $g$ at $v$.\ There also exists a unique automorphism $g_v\in\Aut(\Sigma^*)$ satisfying $g(vw)=g(v)g_v(w)$ for every $w\in\Sigma^*.$ The automorphism $g_v$ is called the \emph{section} of $g$ at $v$. The map $p_g: \Aut(\Sigma^*)\longrightarrow \Aut(\Sigma^*)$ defined by $v\longmapsto g_{(v)}$ is called the \emph{portrait} of $g$. We use the multiplication convention $gh := h \circ g$, by which
\[
(gh)_v=g_vh_{g(v)},\qquad (g^{-1})_v= (g_{g^{-1}(v)})^{-1},\qquad (g_{u})_v = g_{uv}.
\]
The first two also hold for labels. The pointwise stabilizer of the $n$th level is denoted
\[
\mathrm{St}(n)=\{g\in \mathrm{Aut}(\Sigma^*)\mid g(v)=v\text{ for every }v\in\Sigma^n\},
\]
and the stabilizer of a vertex $v$ by $\mathrm{st}(v)$. For a subgroup $G\leq \mathrm{Aut}(\Sigma^*)$, we denote $\mathrm{St}_G(n) = \mathrm{St}(n) \cap G$ and $\mathrm{st}_G(v) = \mathrm{st}(v)\cap G$. For every $v\in \Sigma^*$, we define the section map $\psi_v: \mathrm{Aut}(\Sigma^*)\longrightarrow \mathrm{Aut}(\Sigma^*)$ by $\psi_v(g)=g_v$. Note that $\psi_v$ is a group homomorphism when restricted to $\mathrm{st}(v)$. A subgroup $G$ is \textit{self-similar} if $\psi_v(G)\subseteq G$ for every $v\in \Sigma^*$, it is \textit{section-surjective} if $\psi_v(G)=G$ for every $v\in \Sigma^*$ and \textit{fractal} if $\psi_v(\mathrm{st}_G(v))=G$ for every $v\in \Sigma^*$ The \emph{rigid stabilizer} of $v$ is
\[
\mathrm{rst}(v)=\{g\in \mathrm{Aut}(\Sigma^*):g_{(w)}=1
\text{ for every }w\notin v\Sigma^*\},
\]
and $\mathrm{rst}_G(v) = \mathrm{rst}(v) \cap G$. If $g\in \mathrm{Aut}(\Sigma^*)$, we denote $\delta^v(g)$ the unique element in $\mathrm{rst}(v)$ such that $(\delta^v(g))_v=g$. For $n\geq0$, the \emph{$n$-th rigid level stabilizer} is
\[
\mathrm{Rst}(n)=\prod_{v\in\Sigma^n}\mathrm{rst}(v),\qquad \mathrm{Rst}_G(n)=\prod_{v\in\Sigma^n}\mathrm{rst}_G(v),
\]
For self-similar groups $G$, we will make frequent use of
the \emph{rigid-section subgroups}
\[
Q_v=\psi_v(\mathrm{rst}_G(v))\leq G,
\qquad v\in\Sigma^*.
\]
That is, $x\in Q_v$ if and only if $\delta^v(x)\in G$. The inclusion $Q_v\leq G$ follows from self-similarity.
In that case, we also set
\[
K_G=\bigcap_{v\in\Sigma^*}Q_v.
\]
Thus $k\in K_G$ precisely when  $\delta^v(k)\in G$ for every vertex $v$. In particular, $K_G\leq Q_v$ for every $v$. 
We say that $G$ is \emph{level-transitive} if it acts transitively on
$\Sigma^n$ for every $n$. It is a \emph{branch group} if it is
level-transitive and $[G:\mathrm{Rst}_G(n)]<\infty$ for every $n$. A subgroup $K\leq G$ is \textit{branching} if it is non-trivial and $\psi(\mathrm{St}_K(1))\geq K^d$. Whenever $G$ contains such a subgroup $K$, we say that $G$ is \textit{weakly regularly branched} (\textit{over $K$}). If moreover $[G:K]<\infty$, then $G$ is \textit{regularly branched} (\textit{over $K$}). If, in addition, $G$ is level-transitive, we say that $G$ is (\textit{weakly}) \emph{regular branch}. The subgroup over which a group branches (weakly) regularly need not be unique. However, it is a standard fact that a self-similar group $G$ is weakly regularly branched if and only if $K_G\neq 1$, and regularly branched if and only if moreover $[G:K_G]< \infty$. Furthermore, $K_G$ is the union of all the branching subgroups $K\leq G$; for that reason, the group $K_G$ is called the \emph{maximal branching subgroup}.

The group $\Aut(\Sigma^*)$ carries a profinite topology, whose
neighborhood basis at the identity consists of the level stabilizers. Throughout the paper, whenever we make reference to topological aspects of $\Aut(\Sigma^*)$, this will be the topology under consideration. Note that the subgroups
$\mathrm{rst}_G(v)$ are closed whenever $G$ is. Moreover, the maps $\psi_v$ are continuous. A chain of reasoning we will very often follow is that, since $\Aut(\Sigma^*)$ is both compact and Hausdorff, continuous functions from $\Aut(\Sigma^*)$ to itself are closed. This is true because closed subsets of compact spaces are compact, continuous images of compact subsets are compact, and compact subsets of Hausdorff spaces are closed. In particular, when $G$ is closed, $Q_v=\psi_v(\mathrm{rst}_G(v))$ is closed for every $v\in \Sigma^*$, and thus so is $K_G =\bigcap_{v\in \Sigma^*}Q_v$.

\subsection{Tree shifts, finite type, and soficity}\label{subsec:prel-treeshifts}
We now introduce tree shifts, shifts of finite type and soficity, as well as their known connections when restricted to groups.

Let $A$ be a finite alphabet. A configuration is a labeling
$x\in A^{\Sigma^*}$. We denote $x_{(v)}$ instead of $x(v)$ in accordance with the notation of groups acting on rooted trees. For each $v\in\Sigma^*$, its section (or shift)
$x_v$ is defined by $(x_v)_{(w)}=x_{(vw)}$. The space $A^{\Sigma^*}$ is endowed with the prodiscrete topology. A \emph{tree shift} is a closed subset $X\subseteq A^{\Sigma^*}$ that
is invariant under the \textit{shift} maps (which we will call section maps, in accordance with the group setting) $\psi_v: A^{\Sigma^*} \longrightarrow A^{\Sigma^*}$ where $\psi_v(x)=x_v$. 

Let us now recall what tree shifts of finite type are. A \emph{block of depth $n$} is a labelling of the finite subtree
\[
\Sigma^{(n)}
=
\bigcup_{k=0}^{n-1}\Sigma^k.
\]
A tree shift $X$ is said to be \emph{of finite type} if there exists
$n\geq0$ and a finite collection $\mathcal{P}$ of blocks of depth $n$ such that $x\in X$ if an only if $\pi_n(x_v)\in \mathcal{P}$ for every $v\in \Sigma^*$, where $\pi_n(x_v)$ denotes the projection of $x_v$ onto the first $n-1$ levels.

Regarding soficity, let $X\subseteq A^{\Sigma^*}$ and $Y\subseteq B^{\Sigma^*}$ be tree shifts, where $A$ and $B$ are finite alphabets. A \emph{cellular automaton} is a continuous map $\mu:Y\longrightarrow X$ that commutes with the section maps, i.e., $\mu(y)_v=\mu(y_v)$ for every $y\in Y$ and $v\in\Sigma^*$. A tree shift $X\subseteq A^{\Sigma^*}$ is called \emph{sofic} if there exist a finite alphabet $B$, a tree shift of finite type $Y\subseteq B^{\Sigma^*}$, and a cellular automaton $\mu:Y\longrightarrow X$ such that $\mu(Y)=X$.

This topological definition has a precise automata-theoretic interpretation. Indeed, it was shown in \cite[Corollary 3.20.]{CeccheriniSilbersteinCoornaertFiorenziSunic} that a tree shift is sofic if and only if it is the language of a finite unrestricted Rabin automaton. There is, however, another characterization of soficity, which is particularly convenient for the purposes of this work; a characterization in terms of context equivalence.

Roughly speaking, two configurations are context equivalent if they are interchangeable as sections; see \cref{def:context equivalence} for the formal definition. We provide an illustrative explanation of $a\sim_X b$ in \cref{fig:context equivalence}.

% In the preamble:
\usetikzlibrary{arrows.meta}
\definecolor{contextblue}{RGB}{0,112,120}

% In the document:
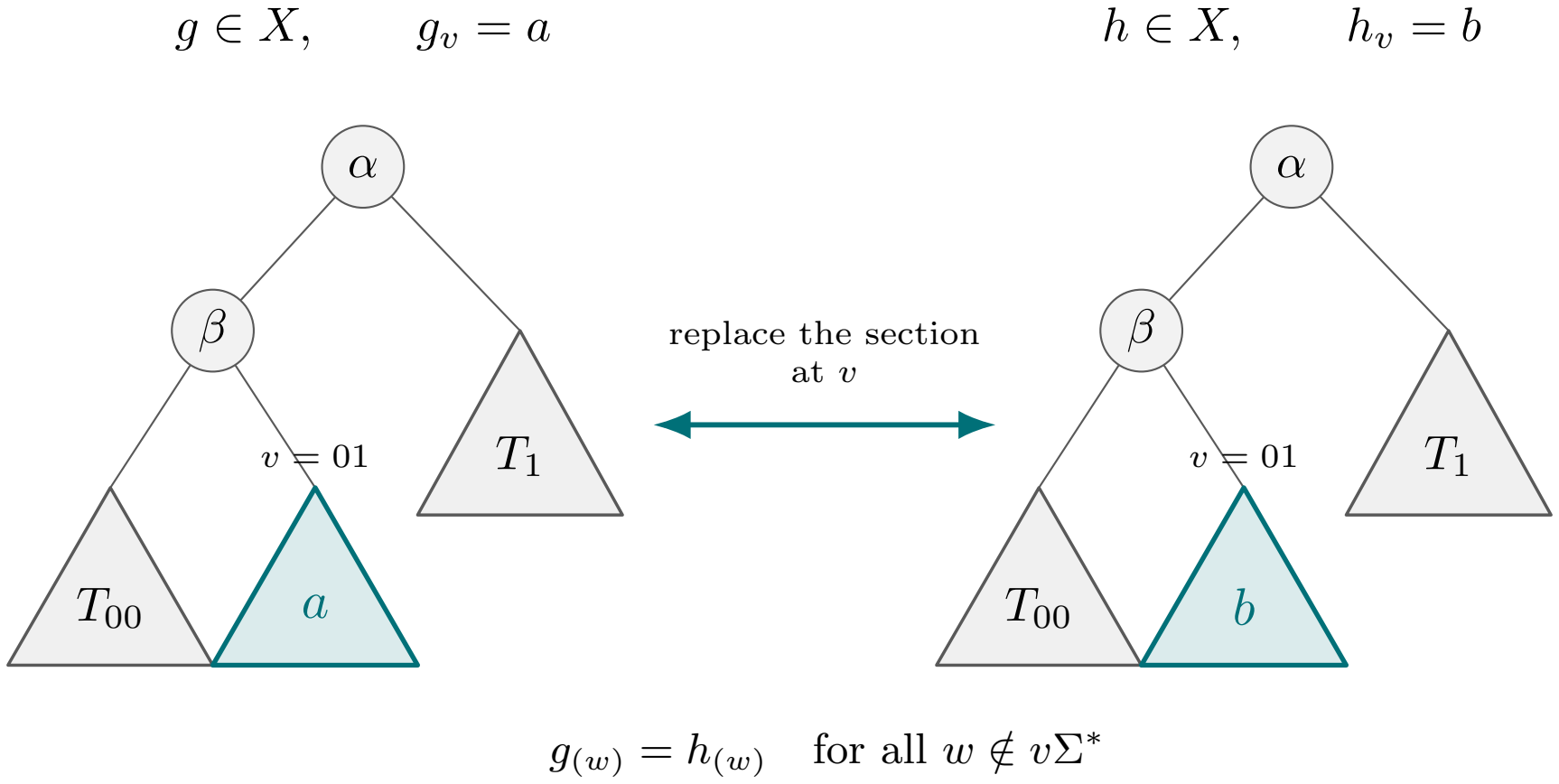
\begin{figure}[htbp]
\centering
\begin{tikzpicture}[
  >=Latex,
  every path/.style={line cap=round,line join=round},
  ancestor/.style={
    circle,draw=black!65,fill=black!5,
    minimum size=6mm,inner sep=0pt
  },
  unchanged/.style={
    draw=black!65,fill=black!6,line width=.65pt
  },
  inserted/.style={
    draw=contextblue,fill=contextblue!14,line width=1pt
  }
]

\foreach \dx/\conf/\sect in {0/g/a,6.8/h/b}{
  \begin{scope}[xshift=\dx cm]

    % Identical labels outside v\Sigma^*
    \node[ancestor] (root) at (0,0) {$\alpha$};
    \node[ancestor] (zero) at (-1.10,-1.20) {$\beta$};

    \draw[black!65] (root)--(zero);
    \draw[black!65] (root)--(1.15,-1.20);
    \draw[black!65] (zero)--(-1.85,-2.35);
    \draw[black!65] (zero)--(-0.35,-2.35);

    % Unchanged subtree at vertex 1
    \path[unchanged]
      (1.15,-1.20)--(.40,-2.55)--(1.90,-2.55)--cycle;
    \node at (1.15,-2.12) {$T_1$};

    % Unchanged subtree at vertex 00
    \path[unchanged]
      (-1.85,-2.35)--(-2.60,-3.65)
      --(-1.10,-3.65)--cycle;
    \node at (-1.85,-3.23) {$T_{00}$};

    % Section at v=01: a in g, b in h
    \path[inserted]
      (-.35,-2.35)--(-1.10,-3.65)
      --(.40,-3.65)--cycle;

    \node[text=contextblue,font=\large]
      at (-.35,-3.22) {$\sect$};

    \node[above,font=\scriptsize]
      at (-.35,-2.32) {$v=01$};

    \node[above,font=\normalsize]
      at (0,.73)
      {$\conf\in X,\qquad \conf_v=\sect$};

  \end{scope}
}

% Replacement in both directions
\draw[<->,contextblue,line width=1.1pt]
  (2.12,-1.89)--(4.64,-1.89)
  node[midway,above=5pt,align=center,
       text=black,font=\scriptsize]
  {replace the section\\ at $v$};

% Exterior labels remain unchanged
\node[font=\small] at (3.4,-4.30)
  {$g_{(w)}=h_{(w)}
    \quad\text{for all }w\notin v\Sigma^*$};

\end{tikzpicture}

\caption{Illustration of context equivalence for
$\Sigma=\{0,1\}$. Whenever $a$ occurs as the section of
some $g\in X$ at a vertex $v$, it can be replaced by $b$
to obtain $h\in X$ without changing any labels outside
$v\Sigma^*$, and conversely.}
\label{fig:context equivalence}
\end{figure}

This defines an equivalence relation on any subset $X\subseteq A^{\Sigma^*}$ and, as it turns out (see \cref{intro-thm:sofic-finite context}), a tree shift $X$ is sofic if and only if it has finitely many context classes.

The main idea of the paper is to bring context analysis to the group setting, in order to provide information about soficity via the mentioned characterization. Indeed, the portrait map $p:\Aut(\Sigma^*)  \longrightarrow  \mathrm{Sym}(\Sigma)^{\Sigma^*}$ with $p(g) = p_g$, where $p_g$ is the map defined in \cref{sec:prel-groups}, is a homeomorphism. Thus,
for a self-similar subgroup $G$, the set of portraits of its elements
is shift-invariant, and it is a tree shift precisely when $G$ is moreover closed.
In that case, we call $G$ \emph{a sofic tree shift group},\emph{ a group of finite type} or \emph{a finite context group} when its
portrait tree shift has the corresponding property.

The connection between groups of finite type and regularly branched
groups goes back to Grigorchuk. In particular, Grigorchuk proved that a group of finite type is self-similar
and regularly branched \cite[Proposition~7.5]{Grigorchuk2011}. This
relationship was further clarified by \v{S}uni\'c, who proved in \cite[Theorem 3]{SunicHausdorff} that a group $G$ is defined by patterns
of size $s+1$ if and only if it is a closed self-similar group regularly branching over its $s$ level stabilizer. Since every closed, self-similar, regularly branched group branches regularly over some level stabilizer, we obtain \cref{thm:finite type-branching-criterion}.

We point out that their definition of regular branching, and therefore the theorems we are now recalling, requires that $G$ be level transitive. However, one checks that such a condition is not used in any of their arguments. Consequently, finite type and our version of regular
branching are equivalent for closed self-similar groups. This allows us to
reformulate the question whether a closed self-similar group is of finite type as a question about the index of its maximal branching subgroup. 

\section{The algebraic structure of contexts}\label{sec:context-structure}

Throughout this section, $G\leq\Aut(\Sigma^*)$ is an arbitrary
self-similar group. We now specialize the context relation to portrait spaces of groups. Our first aim is to describe the context of an element directly in terms of the section structure of the group. This description will then allow us to relate finite context to branching.

\subsection{Vertex sets and context subgroups}\label{subsec:characterization}

The first invariant records where an element can occur as a section.

\begin{definition}
For $g\in G$, its \emph{vertex set} is
\[
V_G(g)=\{v\in\Sigma^*:f_v=g\text{ for some }f\in G\}.
\]
We write $V(g)$ when the group is understood, and set
$V(G)=\{V(g):g\in G\}$.
\end{definition}

Since $g_\varepsilon=g$, every vertex set contains $\varepsilon$.
The second invariant, as a function of $V(g)$, measures which rigid modifications can be performed at the vertices $v\in V(g)$.

\begin{definition}
For $g\in G$, its \emph{context subgroup} is
\[
K_g=\bigcap_{v\in V(g)}Q_v.
\]
\end{definition}

That is, $a\in K_g$ if and only if $\delta^v(a)\in G$ for every $v\in V(g)$. In particular, $K_g$ depends only on $V(g)$; hence $V(g)=V(h)$
implies $K_g=K_h$. The definition of these two objects is justified by the characterization of context equivalence stated in \cref{intro-thm:contextcharacterization}.

%\begin{theorem}\label{thm:contextcharacterizati%on}
%Let $g,h\in G$. Then $g\sim_G h$ if and only if
%\[
%V(g)=V(h)
%\qquad\text{and}\qquad
%Kg=Kh,
%\]
%where $K:=K_g=K_h$. 
%\end{theorem}

\begin{proof}[Proof of \cref{intro-thm:contextcharacterization}]
Suppose first that $g\sim_{G}h$ and let $v\in V(g)$. Then there exists $a\in G$ such that $a_v=g.$ By definition of $\sim_G$, there also exists $b\in G$ such that $b_v=h$. Hence $v\in V(h).$ Therefore $V(g)\subseteq V(h),$ and symmetry gives $V(g)=V(h).$ Consequently, $K_g=K_h:=K.$ We now compare the two elements inside a fixed occurrence. Let
$v\in V(g)$ and choose $a,b\in G$ which agree outside the subtree
rooted at $v$ and satisfy $a_v=g$ and $b_v=h.$ Then 
\[
(ab^{-1})_v = a_vb^{-1}_{a(v)} = a_v(b_{b^{-1}(a(v))})^{-1} = a_v(b_v)^{-1} = gh^{-1}
\]
since $a(v)=b(v)$. Similarly, for every $w\in \Sigma^*\setminus v\Sigma^*$ we obtain
\[
(ab^{-1})_{(w)} = a_{(w)}(b_{(b^{-1}(a(w)))})^{-1} = a_{(w)}(b_{(w)})^{-1}=1.
\]
Hence $gh^{-1}\in Q_v.$ Since this holds for every $v\in V(g)$, $gh^{-1}\in K.$ Thus $Kg=Kh.$

Conversely, suppose that $V(g)=V(h) \text{ and }
Kg=Kh,$ where $K=K_g=K_h$. Then $hg^{-1}\in K.$ Let $a\in G$ such that $a_v=g$; in particular, $v\in V(g)$. Since $K\leq Q_v$, we obtain $hg^{-1} \in Q_v$, so $b=\delta^v(hg^{-1})\in G$. But then $c:=ba$ satisfies $c_{(w)}=a_{(w)}$ for every $w\in \Sigma^*\setminus v\Sigma^*$ and $c_v=b$. Applying the same argument
to $gh^{-1}\in K$ gives $g\sim_G h$.
\end{proof}

Thus a context class is determined by its vertex set and a right coset
of the corresponding context subgroup. One of the most immediate consequences of \cref{intro-thm:contextcharacterization} is that regular branching already implies finite context, which may be seen as a generalization, from the profinite setting to abstract groups, of the standard fact that finite type groups are always sofic tree shift groups. Recall that the main goal of the current work is to study the converse implication.

\begin{proposition}\label{prop:regbr-fincon}
    Let $G\leq \mathrm{Aut}(\Sigma^*)$ be a self-similar group. If $G$ is regularly branched, then it is finite context.
\end{proposition}

\begin{proof}
    Let $[G:K_G] = m$ and suppose that $a,b\in G$ are such that $ab^{-1}\in K_G$. If $v\in V(b)$, there is some $g\in G$ such that $g_v=b$. Since $ab^{-1}\in K_G\leq Q_v$, $r=\delta^v(ab^{-1})\in G$. But then $(rg)_v=r_vg_{r(v)}= r_vg_{v} = ab^{-1}b=a$, hence $v\in V(a)$. The symmetric argument proves $V(a)=V(b)$, thus $K:=K_a=K_b$. Finally, note that $K_G\leq K_f$ for every $f\in G$; in particular $ab^{-1}\in K_G\leq K$, which by \cref{intro-thm:contextcharacterization} implies $a\sim_Gb$, and we have proved that there are at most $m$ context classes.
\end{proof}

For $v\in\Sigma^*$, put $G_v=\psi_v(G)
=\{g\in G:v\in V(g)\}.$ Note that $G_v$ need not be a subgroup since $\psi_v$ is not in general a
homomorphism on all of $G$. The families $V(G)$ and $\{G_v:v\in\Sigma^*\}$ are dual to each other; in particular, one is finite if and only if the other one is.

\begin{proposition}\label{prop:vertex-section-finiteness}
The set $V(G)$ is finite if and only if the set
$\{G_v:v\in\Sigma^*\}$ is finite.
\end{proposition}

\begin{proof}
If $V(G)$ consists of $r$ sets, then $G_v$ is determined by
which of those $r$ sets contain $v$. Indeed, suppose that $u$ and $w$ are contained in exactly the same sets of $V(G)$. If $g\in G_u$, by definition $u \in V(g)$; but then $w\in V(g)$, which by definition implies $g\in G_w$. Thus $G_u\subseteq G_w$, and symmetry gives $G_u=G_w$ Hence at most $2^r$ distinct
sets $G_v$ occur.

For analogous reasons, if $|\{G_v:v\in\Sigma^*\}|=s$, then
$V(g)=\{v:g\in G_v\}$ is determined by membership of $g$ in
those $s$ sets. Hence at most $2^s$ distinct vertex sets occur.
\end{proof}

In particular, finite context implies that only finitely many distinct section-occurrence sets $G_v$ can arise, since $V(G)$ is finite in that case. As we shall see in \cref{subsec:linked-activity}, the converse does not hold; a group can posses infinitely many context classes despite having a unique vertex set, namely the whole $\Sigma^*$.

\subsection{Finite context and rigid stabilizers}\label{subsec:finite context-rigid}

The next two propositions show that a finite context structure strongly restricts the
rigid stabilizers.

\begin{proposition}\label{prop:finite context-branch}
Let $G\leq\Aut(\Sigma^*)$ be self-similar and finite context.
Then
\[
[G:\mathrm{Rst}_G(n)]<\infty
\qquad\text{for every }n\geq0.
\]
More precisely, if $G$ has $m$ context classes, then
\[
[\mathrm{St}_G(n):\mathrm{Rst}_G(n)]\leq m^{d^n}.
\]
\end{proposition}

\begin{proof}
For each vertex $v$, put $A_v=\psi_v(\mathrm{st}_G(v))$ and observe that $Q_v\leq A_v$.
Suppose that $a,b\in A_v$ are context equivalent. By \cref{intro-thm:contextcharacterization}, and since $v\in V(a)=V(b)$, $ab^{-1}\in Q_v$, hence $Q_va=Q_vb$. Therefore, $[A_v:Q_v]\leq m$ for every $v\in \Sigma$. Fix $n\geq0$. Taking the sections at level $n$ defines an
injective homomorphism
\[
\varphi_n:\mathrm{St}_G(n)\longrightarrow
\prod_{v\in\Sigma^n}A_v,
\qquad g\longmapsto(g_v)_{v\in\Sigma^n}.
\]
A standard fact is that $\varphi_n(\mathrm{Rst}_G(n))
 =\prod_{v\in\Sigma^n}Q_v.$ Consequently,
\[
\begin{aligned}
[\mathrm{St}_G(n):\mathrm{Rst}_G(n)] =[\varphi_n(\mathrm{St}_G(n)):
    \varphi_n(\mathrm{Rst}_G(n))]
\leq\prod_{v\in\Sigma^n}[A_v:Q_v]
 \leq m^{d^n}.
\end{aligned}
\]
Since $\mathrm{St}_G(n)$ has finite index in $G$, the same is
true of $\mathrm{Rst}_G(n)$.
\end{proof}

\begin{corollary}\label{cor:finite context-branch}
Every level-transitive, self-similar, finite context group is branch.
\end{corollary}

We will prove in \cref{prop:example-infinite contexts} that the converse does not hold, by providing a branch group with infinitely many context classes.

The second restriction is finiteness of the collection of
rigid-section subgroups. 

\begin{proposition}\label{prop:finite-rigid-sections}
Let $G\leq\Aut(\Sigma^*)$ be self-similar and have $m$ context
classes. Then
\[
\left|\{Q_v:v\in\Sigma^*\}\right|\leq 2^m.
\]
\end{proposition}

\begin{proof}
We claim that every $Q_v$ is a union of context classes. Indeed, let $a\in Q_v$ and suppose that
$a\sim_G b$. Since $\delta^v(a)\in G$, replacing $a$ by $b$ yields $\delta^v(b)\in G$, hence $b\in Q_v$. Thus every $Q_v$ is a union of equivalence classes
of $\sim_G$. Since there are $m$ such classes,
there are at most $2^m$ possible unions.
\end{proof}

\subsection{The section-surjective part}\label{sec:secsurjpart}

Among all vertex sets, the full tree $\Sigma^*$ plays a distinguished
role.

\begin{definition}
The \emph{section-surjective part} of $G$ is
\[
G_S=\{g\in G:V(g)=\Sigma^*\}
=\bigcap_{v\in\Sigma^*}G_v.
\]
\end{definition}

Thus $g\in G_S$ if and only if, for every
$v\in\Sigma^*$, there exists $f\in G$ such that $f_v=g.$ In particular, $G=G_S$ if and only if $G$ is section-surjective. For elements of $G_S$, the context subgroup is precisely
the maximal branching subgroup:
\[
K_g
=
\bigcap_{v\in\Sigma^*}
Q_v
=
K_G.
\]
\cref{intro-thm:contextcharacterization} therefore yields
\[
 g,h\in G_S
 \quad\Longrightarrow\quad
 \bigl(g\sim_G h\iff K_Gg=K_Gh\bigr).
\tag{*}
\]
Moreover, $K_G\subseteq G_S$, because every element of $K_G$
occurs as a section at every vertex $v\in \Sigma^*$, by definition. The set $G_S$ is always closed under multiplication. Indeed, if
$g,h\in G_S$ and $v\in\Sigma^*$, choose $a\in G$ with $a_v=g$,
and then $b\in G$ with $b_{a(v)}=h$. The formula
$(ab)_v=a_vb_{a(v)}=gh$ shows that $gh\in G_S$.
Closure under inverses is more subtle; finite context guarantees it.

\begin{proposition}\label{prop:Gss-subgroup}
If $G$ is finite context, then $G_S$ is a subgroup of $G$.
\end{proposition}

\begin{proof}
We have just established closure under multiplication. Let $g\in G_S$; then all positive powers of $g$ belong to $G_S$. Since $G$ has only
finitely many context classes, there are integers $m>n\geq1$ such that
$g^m\sim_G g^n$. By $(\ast)$, $K_Gg^m=K_Gg^n,$ so $g^{m-n}\in K_G\subseteq G_S$. Since $K_G$ is a subgroup,
$g^{-(m-n)}\in K_G\subseteq G_S$, and therefore
\[
g^{-1}=g^{m-n-1}g^{-(m-n)}\in G_S.
\]
Thus $G_S\leq G$.
\end{proof}

We now show that whenever $G_S$ is a subgroup, for instance if $G$ is finite context or section-surjective, then we can identify the contexts of $G_S$ with an actual quotient group.

\begin{proposition}\label{prop:branch-normal-sec-part}
If $G_S$ is a subgroup of $G$, then $K_G\trianglelefteq G_S$.
\end{proposition}

\begin{proof}
We already have $K_G\leq G_S$, so we only need to prove normality. Let $g\in G_S$, $k\in K_G$, and $v\in\Sigma^*$. Choose
$f\in G$ with $f_v=g$, and put $w=f(v)$. Since $k\in Q_w$, $h=\delta^w(k)\in G$, thus
$fhf^{-1}\in\mathrm{rst}_G(v)$ and
\[
(fhf^{-1})_v = f_vh_{f(v)}\bigl(f_{f^{-1}(h(f(v)))}\bigr)^{-1}=  f_vh_wf_v^{-1} = gkg^{-1} = k^{g^{-1}}.
\]
Consequently $k^{g^{-1}}\in Q_v$. As $v$ was arbitrary,
$K_G^{g^{-1}}\leq K_G$. Applying the same argument to
$g^{-1}\in G_S$ gives $K_G^g\leq K_G$, as desired.
\end{proof}

Let us now record these facts explicitly.

\begin{theorem}\label{thm:ss-context-index}
Let $G\leq\Aut(\Sigma^*)$ be self-similar and finite context.
Then $G_S\leq G$, $K_G\trianglelefteq G_S$, and $[G_S:K_G]<\infty.$ More precisely, $G_S/{\sim_G}$ inherits the finite group structure of $G_S/K_G$.
\end{theorem}

\begin{proof}
The subgroup and normality assertions follow from
\cref{prop:Gss-subgroup} and
\cref{prop:branch-normal-sec-part}. By $(\ast)$, two elements of
$G_S$ are context equivalent precisely when they lie in the same
coset of $K_G$. Since there are only finitely many context classes,
the quotient $G_S/K_G$ is finite.
\end{proof}

The theorem gives a useful formulation of the obstruction to
regular branching.

\begin{corollary}\label{cor:ss-index-obstruction}
If $G$ is self-similar and finite context, then
\[
[G:K_G]<\infty
\quad\Longleftrightarrow\quad
[G:G_S]<\infty.
\]
\end{corollary}

\begin{proof}
This follows from $K_G\leq G_S\leq G$ and
$[G_S:K_G]<\infty$.
\end{proof}

The section-surjective case has an especially simple interpretation.

\begin{corollary}\label{cor:section-surjective-context-quotient}
Let $G\leq\Aut(\Sigma^*)$ be self-similar and section-surjective.
Then $K_G\trianglelefteq G$ and
\[
g\sim_G h
\quad\Longleftrightarrow\quad
gK_G=hK_G.
\]
Consequently, the set of context classes is naturally identified
with the quotient group $G/K_G$, and
\[
G\text{ is finite context}
\quad\Longleftrightarrow\quad
G\text{ is regularly branched}.
\]
If, moreover, $G$ is closed, then $G$ is a sofic tree shift group if and only if it is of finite type.
\end{corollary}

\begin{proof}
Since $G_S=G$, \cref{prop:branch-normal-sec-part}
gives $K_G\trianglelefteq G$ (this generalizes \cite[Lemma 1.3.]{BartholdiSiegenthalerZalesskii}, which proved normality for fractal groups). Every $g\in G$ has vertex set
$\Sigma^*$, so \cref{intro-thm:contextcharacterization}
identifies context equivalence with equality modulo $K_G$.
The finite context statement follows, and in the closed case we
apply \cref{thm:finite type-branching-criterion} and \cref{intro-thm:sofic-finite context}.
\end{proof}

The preceding corollary applies, in particular, to fractal groups, which are very common in the literature. For instance, the Basilica group is fractal, but not regular branch; by \cref{cor:section-surjective-context-quotient}, it has infinitely many context classes, even though there is only one vertex-set, namely the whole $\Sigma^*$. This proves that finite context is not equivalent to having finitely many vertex-sets, as announced.

The next section investigates two different ways in which finite
context forces regular branching without assuming $G=G_S$:
almost section-surjectivity, which extends the section-surjective
condition, and the combination of closedness with level-transitivity.

\section{From finite context to finite type}
\label{sec:finite context-branching}

We now investigate conditions under which finite context forces regular branching. By \cref{cor:ss-index-obstruction}, for a finite context group
this is equivalent to the section-surjective part $G_S$ having finite
index. Our first criterion extends section-surjectivity by allowing the
section-surjective part to appear only below a suitable finite cut of
the tree. Our second criterion uses level-transitivity and the
profinite topology to obtain regular branching from the
stabilization of rigid-section subgroups.

\subsection{Almost section-surjectivity}
\label{subsec:almost-section-surjective}

The simplest case of the finite-index criterion is $G=G_S$, already
considered in \cref{cor:section-surjective-context-quotient}.
In this case, context classes are exactly the cosets of $K_G$, and
finite context is equivalent to regular branching. We now extend this conclusion
to a class in which section-surjectivity is only required beyond a
finite collection of vertices.

A subset $P\subseteq\Sigma^*$ is a \emph{complete prefix code} if no
two distinct elements of $P$ are comparable in the prefix order, and
every infinite ray of the tree passes through a vertex of $P$. In
other words, for every $\xi\in\Sigma^{\mathbb N}$, there is a unique
$p\in P$ that is a prefix of $\xi$. We will only consider finite
complete prefix codes.

\begin{definition}\label{def:almost-section-surjective}
A self-similar group $G\leq\Aut(\Sigma^*)$ is \emph{almost
section-surjective} if there exists a finite complete prefix code
$P\subseteq\Sigma^*$ such that
\[
G_v=G_S\qquad\text{for every }v\in P.
\]
\end{definition}

Section-surjectivity implies almost section-surjectivity: if $G=G_S$,
one may take $P=\{\varepsilon\}$. For $P\subseteq\Sigma^*$, write $\mathrm{St}_G(P)=\bigcap_{v\in P} \mathrm{st}_G(v)$. When $P$ is finite, this subgroup has finite index in $G$, since it is contained in some level stabilizer. We are now ready to prove \cref{thm:intro-almost-section-surjective}.
%If $P$ is also a complete prefix code, an element fixing $P$
%pointwise acts trivially outside the union of the subtrees
%$v\Sigma^*$ with $v\in P$; accordingly, it is uniquely determined
%by its sections at the vertices of $P$.

% \begin{theorem}\label{thm:almost-section-surjective}
% Let $G\leq\Aut(\Sigma^*)$ be self-similar, finite context and
% almost section-surjective. Then $G$ is regularly branched.
% \end{theorem}

\begin{proof}[Proof of \cref{thm:intro-almost-section-surjective}]
Choose a finite complete prefix code $P$ such that
$G_v=G_S$ for every $v\in P$.
By \cref{thm:ss-context-index}, the quotient $G_S/K_G$
is a finite group. Since every element of $\mathrm{St}_G(P)$ fixes
all vertices of $P$, taking sections at those vertices gives a
group homomorphism
\[
\begin{aligned}
\mu:\mathrm{St}_G(P)&\longrightarrow
            \prod_{v\in P}G_S/K_G,\qquad
 g\longmapsto (g_vK_G)_{v\in P}.
\end{aligned}
\]
The codomain is finite, so $\ker\mu$ has finite index in
$\mathrm{St}_G(P)$ and hence in $G$. We claim that $\ker\mu\leq K_G$. If $g\in\ker\mu$, then $g_v\in K_G$ for every $v\in P$ and therefore $\delta^v(g_v)\in G$ too for every $v\in P$. Since elements of $P$ are pairwise uncomparable, it follows that $ g=\prod_{v\in P}\delta^v(g_v)$. 

Now let $u\in\Sigma^*$ be arbitrary. For each $v\in P$,
$g_v\in K_G\leq Q_{uv}$, so $\delta^{uv}(g_v)\in G$. Once again, the words in $uP$ are pairwise uncomparable, so $ h=\prod_{v\in P}\delta^{uv}(g_v)$ belongs to $\mathrm{rst}_G(u)$, and its section at $u$ is $g$. It follows that $g\in Q_u$.
Since $u$ was arbitrary, $g\in K_G$, proving the claim. Since $\ker\mu\leq K_G$ and $\ker\mu$ has finite index in $G$, so does $K_G$, and $G$ is regularly branched.
\end{proof}

Thus, in the closed setting, \cref{cor:intro-almost-section-surjective} follows. This extends the section-surjective case and shows that regular
branching can follow from context finiteness without appealing to
level-transitivity; a different mechanism is available when the group is closed and level-transitive.

% \begin{corollary}\label{cor:almost-ss-finite type}
% If $G\leq\Aut(\Sigma^*)$ is almost
% section-surjective, then
% \[
% G\text{ is a sofic tree shift group}
% \quad\Longleftrightarrow\quad
% G\text{ is of finite type}.
% \]
% \end{corollary}

\subsection{The level-transitive case}
\label{subsec:level-transitive}

The following is a standard fact about profinite groups, which we prove shortly for the sake of completeness.

\begin{lemma}\label{lem:nested-conjugate-profinite}
Let $H\leq F$ be closed subgroups of a profinite group $G$.
If $H$ and $F$ are conjugate in $G$, then $H=F$.
\end{lemma}

\begin{proof}
Since $H$ and $F$ are closed, it suffices to show
that $HN/N=FN/N$ for every open normal subgroup $N\trianglelefteq G$. Fix such a subgroup $N$, and set $H_N=HN/N, F_N=FN/N.$ Since $H$ and $F$ are conjugate in $G$,
their images $H_N$ and $F_N$ are conjugate
in the finite group $G/N$. Moreover, $H_N\leq F_N$.
Since conjugate subgroups have the same order,
we conclude that $H_N=F_N.$ This holds for every open normal subgroup $N$.
As $H$ and $F$ are closed, it follows that
$H=F$.
\end{proof}

Recall that for closed groups $G$ each $Q_v$ is closed. In the
level-transitive case, this allows us to combine the finiteness of $\{Q_v\}_{v\in \Sigma^*}$ with
\cref{lem:nested-conjugate-profinite} to obtain \cref{thm:intro-level-transitive}.

% \begin{theorem}\label{thm:intro-level-transitive}
% Let $G\leq\Aut(\Sigma^*)$ be level-transitive. Then
% \[
% G\text{ is a sofic tree shift group}
% \quad\Longleftrightarrow\quad
% G\text{ is of finite type}.
% \]
% \end{theorem}

\begin{proof}[Proof of \cref{thm:intro-level-transitive}]
Since every tree shift of finite type is sofic, we just have to prove the direct. Therefore, assume $G$ is closed, self-similar, level-transitive and finite context, and let us show that it is regular branch. By \cref{prop:finite-rigid-sections}, only finitely
many subgroups $Q_v$ occur. We first observe that
\begin{equation}\label{eq:rigid-sections-suffix-inclusion}
 Q_{uv}\leq Q_v\qquad(u,v\in\Sigma^*).
\end{equation}
Indeed, if $a\in\mathrm{rst}_G(uv)$, then self-similarity
gives $a_u\in\mathrm{rst}_G(v)$; hence
$a_{uv}=(a_u)_v\in Q_v$. Fix a letter $x\in\Sigma$. By
\eqref{eq:rigid-sections-suffix-inclusion}, we have a
descending chain
\[
Q_x\geq Q_{x^2}\geq Q_{x^3}\geq\cdots.
\]
Because only finitely many distinct rigid-section subgroups
occur, there is $N\geq1$ such that $Q_{x^n}=Q_{x^N}=:Q$ $\text{for every }n\geq N.$ We claim that
\begin{equation}\label{eq:rigid-sections-stabilize}
 Q_{uv}=Q_v
 \qquad\text{for every }u,v\in\Sigma^*\text{ with }|v|\geq N.
\end{equation}
By level-transitivity, if $w,w'$ have the same length, then
$Q_w$ and $Q_{w'}$ are conjugate in $G$. In particular, for $|v|\geq N$, the subgroups $Q_v$ and
$Q_{uv}$ are both conjugate to $Q$. Together with
\eqref{eq:rigid-sections-suffix-inclusion}, this gives $Q_{uv}\leq Q_v,$ where the two subgroups are closed and conjugate. By
\cref{lem:nested-conjugate-profinite}, they are equal.
This proves \eqref{eq:rigid-sections-stabilize}. We next show that
\begin{equation}\label{eq:rigid-level-in-KG}
 \mathrm{Rst}_G(N)\leq K_G.
\end{equation}
Take $g\in\mathrm{Rst}_G(N)$. We may write $ g=\prod_{v\in\Sigma^N}\delta^v(g_v)$ with $\delta^v(g_v)\in G$. Let $u\in\Sigma^*$ be arbitrary. By
\eqref{eq:rigid-sections-stabilize},
$Q_{uv}=Q_v$ for each $v\in\Sigma^N$, so $\delta^{uv}(g_v)\in G$. Define $ h=\prod_{v\in\Sigma^N}\delta^{uv}(g_v)$, and notice that $h\in\mathrm{rst}_G(u)$. Moreover, the section
$h_u$ fixes level $N$ and $(h_u)_v=h_{uv}=g_v$. Therefore $h_u=g$, and so $g\in Q_u$.
Since $u$ was arbitrary, $g\in K_G$, proving
\eqref{eq:rigid-level-in-KG}. By \cref{prop:finite context-branch},
$[G:\mathrm{Rst}_G(N)]<\infty$. Together with
\eqref{eq:rigid-level-in-KG}, this yields
$[G:K_G]<\infty$, hence $G$ is regular branch.
\end{proof}

We stress the fact that closedness and level-transitivity are used precisely once in the paper, namely in order to be able to apply \cref{lem:nested-conjugate-profinite}. In particular, whether the first hypothesis can be dropped remains, for the moment, an open problem.

The two sufficient conditions developed in this section have
different origins. Almost section-surjectivity provides a finite
collection of subtrees whose sections can be controlled using the
finite quotient $G_S/K_G$; level-transitivity propagates
stabilization of rigid-section subgroups across all vertices of
a given level. Therefore, these two constitute different mechanisms by which the index of $G_S$ becomes finite in $G$.

\subsection{The failure of the sofic--finite type implication}
\label{subsec:counterexample}

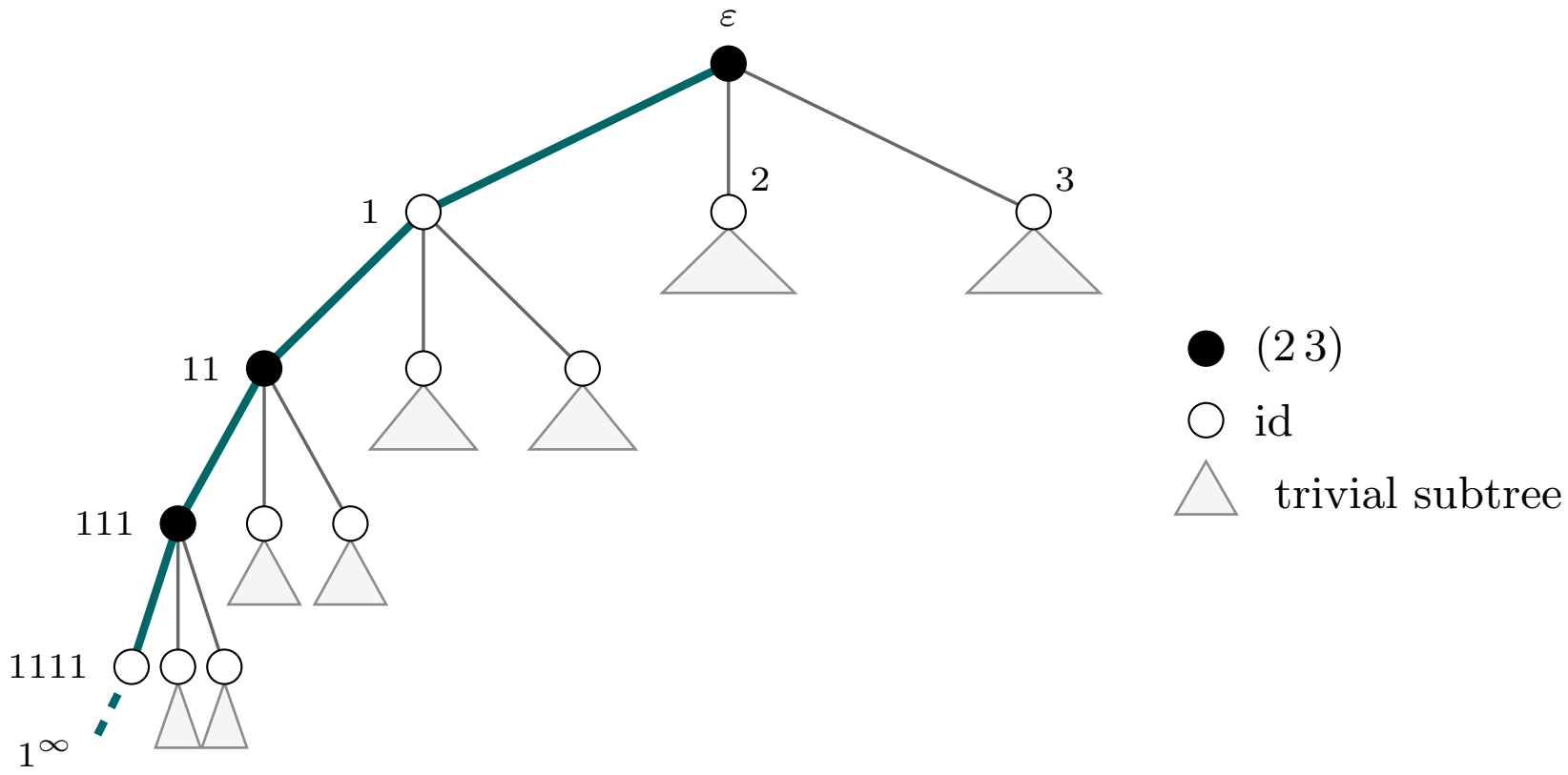
\begin{figure}[htbp]
\centering
\begin{tikzpicture}[
 scale=0.92,
 normaledge/.style={black!60,line width=.65pt},
 rayedge/.style={teal!80!black,line width=1.6pt},
 active/.style={circle,draw=black,fill=black,minimum size=6.8pt,inner sep=0pt},
 inactive/.style={circle,draw=black,fill=white,minimum size=6.8pt,inner sep=0pt},
 subtree/.style={draw=black!45,fill=black!4,line width=.5pt},
 vlabel/.style={font=\scriptsize}
]
\coordinate (r) at (0,0);
\coordinate (a) at (-2.3,-1.12);
\coordinate (b) at (0,-1.12);
\coordinate (c) at (2.3,-1.12);
\coordinate (aa) at (-3.5,-2.3);
\coordinate (ab) at (-2.3,-2.3);
\coordinate (ac) at (-1.1,-2.3);
\coordinate (aaa) at (-4.15,-3.47);
\coordinate (aab) at (-3.5,-3.47);
\coordinate (aac) at (-2.85,-3.47);
\coordinate (aaaa) at (-4.5,-4.55);
\coordinate (aaab) at (-4.15,-4.55);
\coordinate (aaac) at (-3.8,-4.55);
\draw[rayedge] (r)--(a)--(aa)--(aaa)--(aaaa);
\draw[normaledge] (r)--(b) (r)--(c)
 (a)--(ab) (a)--(ac) (aa)--(aab) (aa)--(aac)
 (aaa)--(aaab) (aaa)--(aaac);
\foreach \p/\rad in {b/.50,c/.50,ab/.40,ac/.40,aab/.27,aac/.27,aaab/.17,aaac/.17}{
 \draw[subtree] ($ (\p)+(0,-.12) $) --
   ($ (\p)+(-\rad,-.61) $) --
   ($ (\p)+(\rad,-.61) $) --cycle;
}
\foreach \p in {b,c,ab,ac,aab,aac,aaab,aaac}{\node[inactive] at (\p) {};}
\node[active] at (r) {};
\node[inactive] at (a) {};
\node[active] at (aa) {};
\node[active] at (aaa) {};
\node[vlabel,above=4pt] at (r) {$\varepsilon$};
\node[vlabel,left=5pt] at (a) {$1$};
\node[vlabel,left=5pt] at (aa) {$11$};
\node[vlabel,left=5pt] at (aaa) {$111$};
\node[vlabel,left=5pt] at (aaaa) {$1111$};
\node[vlabel,above right=1pt] at (b) {$2$};
\node[vlabel,above right=1pt] at (c) {$3$};
\draw[rayedge,dashed] (aaaa)--(-4.80,-5.15);
\node[inactive] at (aaaa) {};
\node[vlabel,left] at (-4.80,-5.2) {$1^{\infty}$};
\begin{scope}[shift={(3.6,-2.15)}]
  \node[active] at (0,0) {};
  \node[anchor=west,font=\small] at (.23,0) {$(2\,3)$};
  \node[inactive] at (0,-.54) {};
  \node[anchor=west,font=\small] at (.23,-.54) {$\mathrm{id}$};
  \draw[subtree] (-.23,-1.25)--(0,-.85)--(.23,-1.25)--cycle;
  \node[anchor=west,font=\small] at (.38,-1.08) {trivial subtree};
\end{scope}
\end{tikzpicture}
\caption{A portrait in the distinguished-ray group for $d=3$ and
$A=\langle(2\,3)\rangle$. Black and white vertices indicate activities
$(2\,3)$ and $\mathrm{id}$, respectively. Only vertices on the leftmost
ray $1^{\infty}$ may have nontrivial activity.}
\label{fig:distinguished-ray}
\end{figure}

The preceding results establish the
equivalence between soficity and finite type for several
broad classes of closed self-similar groups. We now show
that this equivalence fails in general. In fact, a counterexample exists in every degree
$d\geq 3$, and its context structure can be remarkably
simple (see \cref{fig:distinguished-ray} for an illustration).

\begin{theorem}
\label{thm:sofic-not-finite type}
Let $d\geq 3$ and fix an alphabet $\Sigma$ with $|\Sigma|=d$. Then there exists an infinite sofic group $G\leq \Aut(\Sigma^*)$ which is not of finite type. Moreover, $G$ has exactly two context classes and $G_S=K_G=\{1\}$.
\end{theorem}

\begin{proof}
Choose a nontrivial subgroup $1\ne A\leq\operatorname{Stab}_{\mathrm{Sym}(\Sigma)}(1)$ and put $\mathcal R=\{1^n:n\geq0\}$. Let $G$ consist of the
automorphisms whose portraits satisfy
\[
g_{(v)}=1\quad(v\notin\mathcal R),
\qquad g_{(1^n)}\in A\quad(n\geq0).
\]
Every element fixes the distinguished ray, and hence multiplication and inversion
of portraits are coordinatewise along $\mathcal R$; this gives an isomorphism $G\cong A^{\mathbb N}$. Moreover,
$G$ is infinite and closed. It is also self-similar: sections at $1^n$
correspond to shifting the sequence of labels, whereas sections at
vertices outside $\mathcal R$ are trivial.

For $v\in\mathcal R$, any element of $G$ can be inserted rigidly at
$v$, simply by prepending trivial activities along the ray. Therefore
$Q_v=G$. For $v\notin\mathcal R$, all elements of $G$ act trivially
on the subtree rooted at $v$, so $Q_v=\{1\}$. Consequently,
\[
K_G=\bigcap_{v\in\Sigma^*}Q_v=\{1\}.
\]

The identity can occur as a section at every vertex, whereas a
nonidentity element can occur precisely at the vertices of
$\mathcal R$. Thus
\[
V(1)=\Sigma^*,\qquad
V(g)=\mathcal R\quad(g\ne1).
\]
For $g\ne1$ we have $K_g=\bigcap_{v\in\mathcal R}Q_v=G,$ while $K_1=K_G=\{1\}$. By
\cref{intro-thm:contextcharacterization}, the two context
classes are exactly
\[
\{1\}\qquad\text{and}\qquad G\setminus\{1\}.
\]
In particular, $G$ is finite context and hence sofic. However,
$K_G=1$, so \cref{thm:finite type-branching-criterion}
shows that $G$ is not of finite type. Finally, since only the identity
occurs as a section at every vertex, $G_S=\{1\}$.
\end{proof}

This proves \cref{thm:intro-counterexample} and 
provides a negative answer to the general question of
whether every sofic self-similar tree shift group is of
finite type. Moreover, the counterexample has only two
context classes, showing that even the simplest nontrivial
context structure does not suffice to guarantee the
finite type property.

From the algebraic perspective developed in
\cref{sec:context-structure}, the obstruction is
particularly transparent. Although $G$ is finite context,
its section-surjective part is trivial and therefore has
infinite index in $G$. Thus the example illustrates
precisely how the finite-index condition on $G_S$ may
fail.

The construction also highlights the role of the root
permutation group. When $d\geq3$, a nontrivial root
permutation may fix a letter, allowing nontrivial
activities to be confined to a distinguished ray.
This mechanism is unavailable in the binary case,
where the unique nontrivial root permutation exchanges
the two letters. The following section will make this last remark explicit.

% Section 5: revised working draft, to follow sections_2_3_revised.tex
% and section_4_revised.tex.
% Requires: tikz with calc, xcolor, graphicx; and an example theorem environment.
% E.g. \newtheorem{example}[proposition]{Example}
% Citation keys FarinaAsategui2025 and SylowSelfSimilarTransitive
% are provisional and must be reconciled with the final bibliography.

\section{Examples and applications}\label{sec:examples-applications}

The preceding sections establish that, although soficity does not imply finite type for arbitrary closed self-similar groups, the equivalence holds under several natural structural assumptions. We now explore the scope of these results through a number of applications and examples. We first establish the sofic–finite type equivalence for infinite closed self-similar subgroups of Sylow pro-\(p\) groups. We then illustrate how almost section-surjectivity extends beyond both section-surjectivity and level-transitivity. Finally, we revisit a construction of Fariña-Asategui to show that even closed self-similar branch groups may have infinitely many context classes.

\subsection{The Sylow pro-$p$ case}\label{subsec:sylow-pro-p}

Let $p$ be prime and let $\sigma=(1\,2\,\cdots\,p)$. We write $W_p = \cdots \wr \langle\sigma\rangle \wr \langle\sigma\rangle $. This is a Sylow pro-$p$ subgroup of $\mathrm{Aut}(\{1,...,p\}^*)$. A standard fact about these groups is that every
infinite self-similar subgroup of $W_p$ is level-transitive \cite[Lemma 2.10.]{Radi2025}. Since finite, self-similar groups are already of finite type, the main theorem of
\cref{subsec:level-transitive} applies without requiring
level-transitivity as an extra hypothesis.

\begin{corollary}\label{cor:sylow-sofic-finite type}
Let $p$ be prime and $G\leq W_p$. Then
\[
G\text{ is a sofic tree shift group}\quad\Longleftrightarrow\quad
G\text{ is of finite type}.
\]
\end{corollary}

In particular, the construction of
\cref{thm:sofic-not-finite type} cannot be
realized inside $W_p$ for prime $p$. Its construction requires a
nontrivial rooted permutation fixing a child, whereas every
nonidentity element of $\langle\sigma\rangle$ is a $p$-cycle. Since the full automorphism group of the binary rooted tree is itself a Sylow pro-$2$ group, we obtain the following unrestricted equivalence in degree two.

\begin{corollary}
\label{cor:intro-binary}
If $|\Sigma|=2$ and $G\leq\Aut(\Sigma^*)$, then
\[
G\text{ is a sofic tree shift group}
\quad\Longleftrightarrow\quad
G\text{ is of finite type}.
\]
\end{corollary}

Altogether, we obtain \cref{cor:intro-sylow}.

\subsection{Almost section-surjectivity without level-transitivity}
\label{subsec:almost-ss-example}

We now give an example of a non-level-transtive, non-section-surjective, almost section-surjective, regularly branched group.

\begin{example}\label{ex:almost-ss-strict}
Let $\Sigma=\{1,2,3,4\}$, $C=\langle(1\,2)\rangle$ and $ B=\langle(1\,2),(3\,4)\rangle$. Let us define $H=\cdots \wr C\wr C$ and $G= H \wr B$.
That is,
\[
G=\{g\in\Aut(\Sigma^*):g_{(\varepsilon)}\in B,
                     \ g_{(v)}\in C\text{ for }v\ne\varepsilon\}.
\]
Then $G$ is a closed self-similar group containing $H$. Its first-level action has two orbits,
$\{1,2\}$ and $\{3,4\}$, so $G$ is not level-transitive. At every non-root vertex $v$, we have $G_v=H$. It follows that $G_S=H\ne G,$ thus $G$ is not section-surjective, but it is almost
section-surjective with the prefix code $P=\Sigma$. In fact, $Q_v=H$ for every $v\ne\varepsilon$, since every element
of $H$ can be inserted rigidly below $v$. We obtain
\[
K_G=H,\qquad [G:K_G]=[B:C]=2.
\]
The group is therefore finite context (indeed, of finite type).
More precisely, its two context classes are $H$ and $G\setminus H$:
for $h\in H$, $V(h)=\Sigma^*$ and $K_h=H$, while for
$g\in G\setminus H$, $V(g)=\{\varepsilon\}$ and $K_g=G$.
\end{example}

Observe that both this group and
the distinguished-ray group have two context classes, but their
section-surjective parts behave very differently.

\subsection{A branch group with infinitely many contexts}
\label{subsec:linked-activity}

\cref{prop:finite context-branch} established that the level rigid stabilizers of a finite context group have finite index. As a consequence, in \cref{cor:finite context-branch} we concluded that self-similar, level-transitive, finite context groups are branch. It is therefore natural to investigate whether the converse holds.

\cref{thm:intro-level-transitive} proves that a closed, self-similar branch
group which is not regular branch cannot be finite context, since branch groups are level-transtive by definition. Incidentally, Fari\~na-Asategui constructed such groups in every degree $d\geq2$
in \cite{FarinaAsategui2025}; hence there exist branch groups which are not finite context. To make the underlying phenomenon
explicit, we describe a particularly transparent construction on the binary tree. The example illustrates that branching alone does not imply finite context, and it allows us to detect infinitely many context classes directly from the section-occurrence sets $G_v=\psi_v(G)$.

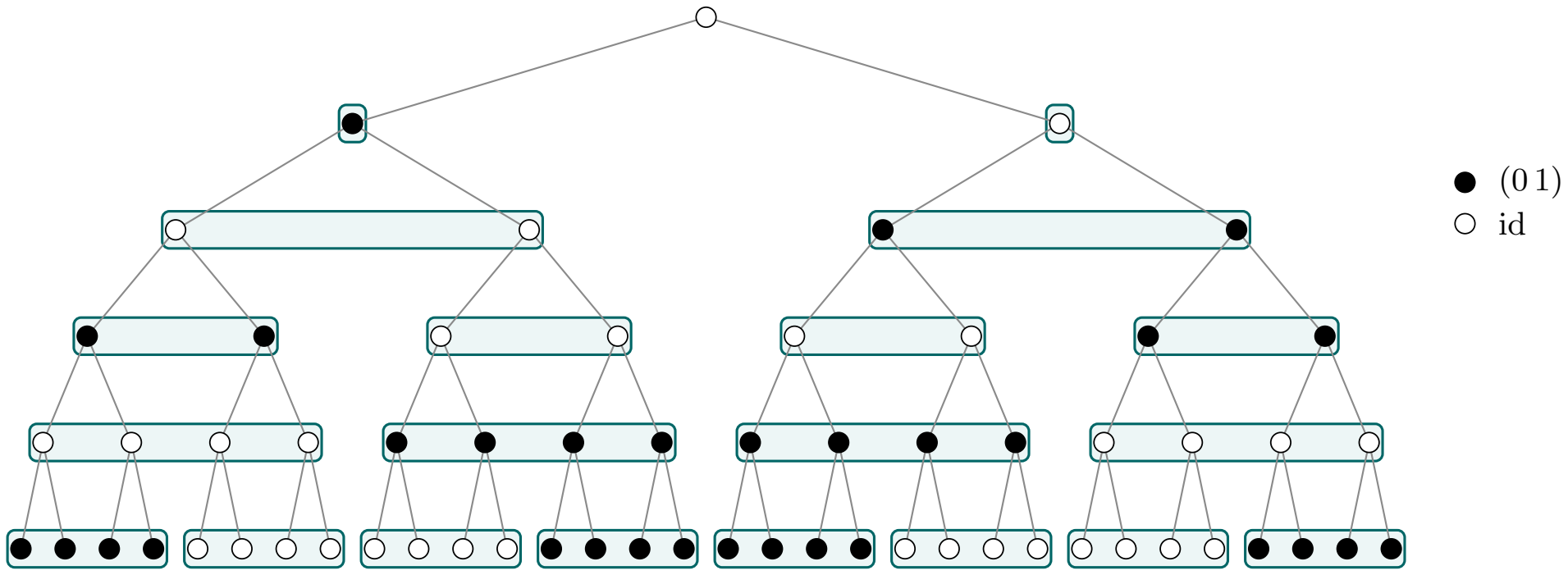
\begin{figure}[htbp]
\centering
\resizebox{\linewidth}{!}{%
\begin{tikzpicture}[
 edge/.style={black!46,line width=.48pt},
 linkbox/.style={draw=teal!80!black,fill=teal!7,
                 line width=.7pt,rounded corners=2pt},
 activity/.style={circle,draw=black,minimum size=5.5pt,inner sep=0pt},
 levlabel/.style={font=\small,anchor=east}
]
\def\W{13.7}
\def\dy{1.03}
% Six displayed levels: 0 through 5.
\foreach \n in {0,...,5}{
  \pgfmathtruncatemacro{\count}{2^\n}
  \pgfmathtruncatemacro{\last}{\count-1}
  \foreach \i in {0,...,\last}{
    \pgfmathsetmacro{\posx}{((\i+.5)/\count-.5)*\W}
    \coordinate (vertex-\n-\i) at (\posx,-\n*\dy);
  }
}
% Linked blocks (same prefix of length ceil(n/2)).
\foreach \n in {1,...,5}{
  \pgfmathtruncatemacro{\k}{ceil(\n/2)}
  \pgfmathtruncatemacro{\groups}{2^\k}
  \pgfmathtruncatemacro{\blocksize}{2^(\n-\k)}
  \pgfmathtruncatemacro{\lastgroup}{\groups-1}
  \foreach \j in {0,...,\lastgroup}{
    \pgfmathtruncatemacro{\first}{\j*\blocksize}
    \pgfmathtruncatemacro{\last}{(\j+1)*\blocksize-1}
    \draw[linkbox]
      ($(vertex-\n-\first)+(-.13,.18)$)
      rectangle ($(vertex-\n-\last)+(.13,-.18)$);
  }
}
% Edges (the child level is n+1, not 2^n).
\foreach \n in {0,...,4}{
  \pgfmathtruncatemacro{\count}{2^\n}
  \pgfmathtruncatemacro{\last}{\count-1}
  \pgfmathtruncatemacro{\next}{\n+1}
  \foreach \i in {0,...,\last}{
    \pgfmathtruncatemacro{\childa}{2*\i}
    \pgfmathtruncatemacro{\childb}{2*\i+1}
    \draw[edge] (vertex-\n-\i)--(vertex-\next-\childa);
    \draw[edge] (vertex-\n-\i)--(vertex-\next-\childb);
  }
}
% The black/white activity of each block is chosen once for the block.
\foreach \n in {0,...,5}{
  \pgfmathtruncatemacro{\count}{2^\n}
  \pgfmathtruncatemacro{\last}{\count-1}
  \pgfmathtruncatemacro{\k}{ceil(\n/2)}
  \pgfmathtruncatemacro{\blocksize}{2^(\n-\k)}
  \foreach \i in {0,...,\last}{
    \pgfmathtruncatemacro{\block}{floor(\i/\blocksize)}
    \pgfmathtruncatemacro{\isblack}{mod(\block+\n+floor(\block/2),2)}
    \ifnum\isblack=1
      \node[activity,fill=black] at (vertex-\n-\i) {};
    \else
      \node[activity,fill=white] at (vertex-\n-\i) {};
    \fi
  }
}
%\foreach \n in {0,...,5}{
%  \pgfmathtruncatemacro{\k}{ceil(\n/2)}
%  \node[levlabel] at (-7.25,-\n*\dy)
%   {$n=\n,\quad k(n)=\k$};
%}
\begin{scope}[shift={(7.35,-1.6)}]
  \node[activity,fill=black] at (0,0) {};
  \node[anchor=west,font=\small] at (.2,0) {$(0\,1)$};
  \node[activity,fill=white] at (0,-.40) {};
  \node[anchor=west,font=\small] at (.2,-.40) {$\mathrm{id}$};
\end{scope}
\end{tikzpicture}%
}
\caption{A portrait of depth 6 of some element in $G$. At level $n$, every block of vertices sharing a prefix of length
$\lceil n/2\rceil$ is enclosed in a teal rectangle. All vertices
in such a block have the same label.}
\label{fig:linked-activities}
\end{figure}

Let $\Sigma=\{0,1\}$, put $\sigma=(0\,1)$, and set
$k(n)=\lceil n/2\rceil$. Consider the group
\begin{equation}\label{eq:linked-activity-definition}
G=\{g\in\Aut(\Sigma^*)\mid   g_{(v)}=g_{(w)}\text{ whenever }|v|=|w|=n,
  v|_{k(n)}=w|_{k(n)}
\}.
\end{equation}
Here $v|_j$ denotes the prefix of $v$ of length $j$.
Thus, at level $n$, activities are constant on each block of
vertices with the same prefix of length $\lceil n/2\rceil$;
see \cref{fig:linked-activities}. We refer to these blocks by \emph{linked blocks}.

This group is a particular instance of Fari\~na-Asategui's family
$G_{\widetilde{\mathcal S}}$. Indeed, start with the diagonal
sequence $S_0=\langle\sigma\rangle$ and
$S_n=D_2(S_{n-1})$ for $n\geq1$, where $D_2$ denotes the
diagonal embedding, and apply the shifted
construction of Proposition~5.7(ii) in \cite{FarinaAsategui2025},
with $\lambda_j=j$. In the notation of that construction,
\[
\widetilde S_{2j}=\psi_j^{-1}(S_j^{\,2^j}),\qquad
\widetilde S_{2j+1}=\psi^{-1}(\widetilde S_{2j}^{\,2})
\quad(j\geq1).
\]
As it is proved in \cite{FarinaAsategui2025}, $G$ is an infinite, closed, self-similar branch group.
Its failure to be regular branch is also established by
Fari\~na-Asategui: the shifted construction has infinitely many
nonzero terms in the sequence $\{s_n(G)\}_{n\geq0}$ (in the present case,
$s_{2j}=2^j$ for $j\geq1$ and $s_{2j+1}=0$), so
\cite[Theorem~3.4 and Corollary~5.8]{FarinaAsategui2025}
apply. We do not reprove these properties here, but we refer to the interested reader to \cite{FarinaAsategui2025}. Since $G$ is an
infinite self-similar subgroup of the binary Sylow pro-$2$ group,
it is also level-transitive.

We now give a direct proof that $G$ has infinitely many context classes,
without appealing to \cref{thm:intro-level-transitive}.

\begin{proposition}\label{prop:example-infinite contexts}
The group $G$ has infinitely many context classes.
\end{proposition}

\begin{proof}
We show that the sets $G_{0^n}=\psi_{0^n}(G)$
are pairwise distinct, and hence, by the discussion after \cref{prop:vertex-section-finiteness}, the group $G$ cannot be finite context. By self-similarity, $G_{0^{n+1}}\subseteq G_{0^n}$ $\text{for every }n\geq0.$ We claim that these inclusions are strict.
For each $n\geq0$, let $g_n\in G$ be the
automorphism whose nontrivial activities are
precisely those at the vertices of $0\Sigma^n$, being all of them active.

Observe that $g_n\in Q_{0^n}$.
Indeed, $\delta^{0^n}(g_n)$ has nontrivial activities precisely at the vertices
of $0^{n+1}\Sigma^n$, which form a linked block
at level $2n+1$. On the other hand, $g_n\notin G_{0^{n+1}}$.
Otherwise, $g_n$ would occur as a section
at $0^{n+1}$. However, all vertices extending
$0^{n+1}$ at level $2n+2$ must have the
same activity, whereas $g_n$ has different
activities on $0\Sigma^n$ and $1\Sigma^n$. Consequently, $g_n\in Q_{0^n}\setminus G_{0^{n+1}},$ and therefore
\[
G_{0^0}\supsetneq G_{0^1}
\supsetneq G_{0^2}\supsetneq\cdots.
\]

Thus the family $\{G_v:v\in\Sigma^*\}$ is infinite.
By \cref{prop:vertex-section-finiteness}, $G$ has infinitely many vertex sets,
and hence infinitely many context classes.
\end{proof}

Thus the non-soficity of this group can be read directly from
the growing family of possible section-occurrence patterns,
independently of its failure of regular branching.

\end{document}